\documentclass[10pt,letterpaper,twocolumn]{article}

\usepackage[T1]{fontenc} 
\usepackage{lmodern} 
\usepackage{microtype}
\usepackage{geometry}
\usepackage{amsmath,amssymb,amsfonts,amsthm}
\usepackage{booktabs,tabularx,array}
\usepackage{url}
\usepackage[hidelinks]{hyperref}
\hypersetup{pdftitle={Invariant Coordinate Subspaces and Reachability Obstructions in Multiobjective Swarm Optimization},pdfauthor={Robert Vrabel}}
 
\newtheorem{proposition}{Proposition}
\newtheorem{lemma}{Lemma}
\newtheorem{corollary}{Corollary}
\theoremstyle{remark}
\newtheorem{remark}{Remark}
\newcommand{\POS}{\operatorname{POS}}
\newcommand{\dist}{\operatorname{dist}}

\title{Invariant Coordinate Subspaces and Reachability Obstructions in Multiobjective Swarm Optimization}
\author{Robert Vrabel\thanks{Institute of Applied Informatics, Automation and Mechatronics, Faculty of Materials Science and Technology, Slovak University of Technology in Bratislava, Jana Bottu 25, 917 24 Trnava, Slovakia. E-mail: \texttt{robert.vrabel@stuba.sk}.}}
\date{}

\begin{document}
\maketitle
\vspace{-2.3em}

\begin{abstract}
	State-dependent random perturbations in population-based optimization may collapse to point masses on invariant coordinate sets. We establish this obstruction for the particle-update equations of adaptive multiobjective triple competitive swarm optimization (AMTCSO) introduced by Qiao, Huang, and Meng (\emph{IEEE Transactions on Evolutionary Computation}, 2026). Under the componentwise interpretation of their explosion amplitude and explicit leader-selection, winner-velocity-retention, and boundary conditions, the updates preserve coordinate subspaces along every sample path. We construct a smooth biobjective problem and an initialization for which every particle remains separated from the Pareto-optimal set by a fixed positive lower bound. Under the same conditions, a coincident population with zero velocities gives a further obstruction for both componentwise and scalar-distance amplitudes, provided that selection is defined at ties without injecting variation. These results contradict the universal almost-sure convergence conclusion of Theorem~1 of the cited work for the respective classes of mechanisms, which its stated hypotheses do not exclude. We further demonstrate failures of the asserted uniform coordinate reachability and automatic winner monotonicity, and identify missing conditions in the two-state Markov and hitting-probability arguments. The results clarify the stochastic requirements underlying population-wide convergence guarantees.
\end{abstract}

\par\vspace{0.35em}\noindent\textbf{Keywords:} multiobjective optimization; stochastic swarm algorithms; invariant subspaces; almost-sure convergence; counterexamples.

\section{Introduction}

Almost-sure convergence guarantees for stochastic population-based optimization require control of the support of the transition kernels and the persistence of favorable events over successive generations. Random-search theory makes clear that convergence conclusions require properties of the search process, not just the presence of random sampling \cite{soliswets1981}. Likewise, analytical studies of particle-swarm dynamics emphasize the role of the actual state-update mechanism \cite{clerckennedy2002}. In particular, state-dependent perturbation amplitudes can make otherwise continuous random updates degenerate: a coordinate with zero amplitude receives no noise, regardless of the nominal distribution of the random vector.

This support degeneration has a direct implication for multiobjective optimization. If a population process preserves a set of states separated from the Pareto-optimal set, every trajectory initialized there violates any asserted universal population-wide convergence guarantee. We establish this obstruction for a published family of stochastic particle updates and identify the precise assumptions on which invariance depends.

Qiao, Huang, and Meng \cite{qiao2026} introduced an adaptive multiobjective triple competitive swarm optimization (AMTCSO) method as part of a data-driven dynamic multiobjective optimization framework for municipal solid waste incineration. Their Theorem~1 asserts an almost-sure convergence property for the population under continuity of the objectives on a bounded domain. The theorem and its proof are formulated for the algorithm in a fixed environment; the surrounding application uses additional dynamic-response mechanisms.

We analyze the update equations used in that convergence proof. The first result establishes coordinate invariance for the loser, runner-up, and winner transitions. A smooth biobjective problem then supplies an admissible initialization whose population remains separated from the Pareto-optimal set along every sample path. Under the componentwise interpretation of the explosion amplitude, this gives a counterexample to the population-wide conclusion of Theorem~1 of \cite{qiao2026} for every well-defined transition mechanism satisfying assumptions (A1)--(A3) below. A second construction under (A1)--(A3) uses coincident particles and applies also to a scalar-distance amplitude, provided that the required selections at ties are defined without injecting variation. The stated hypotheses do not exclude these mechanisms.

These constructions disprove the coordinate-reachability premise invoked in the published argument for the corresponding mechanisms. We also give an independent counterexample to automatic winner monotonicity and examine the unjustified reduction of the population process to a two-state Markov chain. These results identify distinct mathematical obstructions in the asserted convergence proof.

\section{Optimization Setting and the Convergence Claim}

Let $\Omega\subset\mathbb R^n$ be the feasible search space, and let $F=(f_1,\ldots,f_m)$ be an objective map to be minimized in the Pareto sense. A feasible point $y$ dominates $x$ if $f_r(y)\leq f_r(x)$ for all $r$ and at least one inequality is strict. The set of nondominated feasible points is denoted by $\POS$.

For nonempty $S\subset\mathbb R^n$ and a population $P^k=(P_1^k,\ldots,P_N^k)$, write
\begin{align}
 \dist_1(x,S)&:=\inf_{z\in S}\|x-z\|_1,\label{eq:point-distance}\\
 \Delta_1(P^k,S)&:=\max_{1\leq i\leq N}\dist_1(P_i^k,S).\label{eq:population-distance}
\end{align}
The population-wide statement of Theorem~1 in \cite{qiao2026} takes the form
\begin{equation}
 \Pr\!\left\{\lim_{k\to\infty}\Delta_1(P^k,\POS)
 \leq\varepsilon\right\}=1
 \label{eq:claimed}
\end{equation}
for sufficiently small $\varepsilon>0$. Neither the theorem nor Algorithm~3 in \cite{qiao2026} imposes a full-support initialization or a nonzero-velocity requirement on the initial population.

We consider the class of transition mechanisms governed by equations (22)--(25) of \cite{qiao2026} under three explicit conditions: (A1) the leader $LD^k$ is selected from the current population; (A2) winner-velocity components not assigned by the update are retained; and (A3) a boundary operation leaves a computed interior position coordinate and its associated velocity component unchanged. These assumptions permit arbitrary leader-selection and boundary rules consistent with them. For the coordinate-invariance result we additionally use the componentwise interpretation of the explosion amplitude in equation (25) of \cite{qiao2026}; the scalar-distance interpretation is considered separately below. The original paper describes an adaptively selected population leader, but gives no complete leader-selection formula; its winner equations assign positions but no velocities. Table~\ref{tab:source} summarizes the published update equations and the conditions used in our analysis.

\begin{table}[t]
\centering
\caption{Published update specifications and conditions of the invariant-subspace analysis.}
\label{tab:source}
\footnotesize
\renewcommand{\arraystretch}{1.10}
\begin{tabularx}{\columnwidth}{@{}>{\raggedright\arraybackslash}p{0.29\columnwidth}X@{}}
\toprule
\textbf{Source item} & \textbf{Statement and analytical treatment}\\
\midrule
Theorem~1; Alg.~3 & Neither full-support initialization nor nonzero initial velocities are assumed; deterministic initialization is admissible under the stated hypotheses.\\
Leader $LD$; Eq.~(23) & An adaptively selected population leader is mentioned; (A1) explicitly requires selection from the current population.\\
Eqs.~(22)--(23) & Position and velocity updates for losers and runner-ups are used as displayed.\\
Eqs.~(24)--(25) & Winner position is assigned, with no velocity equation; (A2) retains unassigned velocity components. The amplitude notation is ambiguous: componentwise scaling is used for coordinate invariance, and scalar-distance scaling is also examined.\\
Boundary operations & (A3) preserves a computed interior position coordinate and its associated velocity.\\
SDR and archive & Theorem~1 is treated in a fixed environment; any external state injection requires a separate transition specification.\\
\bottomrule
\end{tabularx}
\end{table}

\section{Invariant Coordinate Subspaces}

Let $P_i^k\in\mathbb R^n$ and $V_i^k\in\mathbb R^n$
denote the position and velocity of particle $i$ at
generation $k$, and let $LD^k$ denote the leader.
For a loser, equation (22) of \cite{qiao2026} gives,
coordinatewise,
\begin{align}
	V_{l,d}^{k+1}
	&=\lambda_{1,d}^k V_{l,d}^{k}
	+\lambda_{2,d}^k(P_{w,d}^{k}-P_{l,d}^{k}),
	\label{eq:loser-v}\\
	P_{l,d}^{k+1}
	&=P_{l,d}^{k}+V_{l,d}^{k+1}
	+\lambda_{1,d}^{k}(V_{l,d}^{k+1}-V_{l,d}^{k}).
	\label{eq:loser-p}
\end{align}
The runner-up update, equation (23) of
\cite{qiao2026}, is
\begin{align}
	V_{u,d}^{k+1}
	&=\lambda_{1,d}^k V_{u,d}^{k}
	+\psi^k\lambda_{2,d}^k(LD_d^k-P_{u,d}^{k}),
	\label{eq:runner-v}\\
	P_{u,d}^{k+1}
	&=P_{u,d}^{k}+V_{u,d}^{k+1}. 
	\label{eq:runner-p}
\end{align}
Here, $\lambda_{1,d}^k$ and $\lambda_{2,d}^k$
are the coordinate components of random vectors in $[0,1]^n$ at generation $k$, and $\psi^k$ is the adaptive runner-up learning rate.

Equation (25) of \cite{qiao2026} writes the explosion perturbation as a product of $|P_w^k-LD^k|$ and a Gaussian random vector, without specifying whether the amplitude is componentwise or a scalar distance. Under the componentwise interpretation, each candidate has the form
\begin{equation}
	Z_j^k=P_w^k+|P_w^k-LD^k|\odot N_j,
	\quad j=1,\ldots,N_s,
	\label{eq:spark}
\end{equation}
where $N_s$ is the number of generated sparks,
$N_j$ is a Gaussian random vector, $|\cdot|$
acts componentwise, and $\odot$ denotes
componentwise multiplication.
Equations (24)--(25) of \cite{qiao2026} select a candidate as the next winner position. The scalar-distance interpretation instead gives $Z_j^k=P_w^k+\|P_w^k-LD^k\|_2N_j$. If $P_w^k=(a,c)^\top$ and $LD^k=(b,c)^\top$ with $a\ne b$, its second coordinate is $c+|a-b|N_{j,2}$, which need not equal $c$. The coordinate-invariance result below concerns \eqref{eq:spark}.

\begin{proposition}[Invariant coordinate subspace]
	\label{prop:invariant}

Let $D\subseteq\{1,\ldots,n\}$ be nonempty, and let $c=(c_d)_{d\in D}$, with every $c_d$ in the interior of its admissible coordinate interval. Suppose that at generation $k$,
\begin{equation}
 P_{i,d}^k=c_d,\qquad V_{i,d}^k=0,
 \quad i=1,\ldots,N,\quad d\in D,
 \label{eq:invariant-state}
\end{equation}
and that $LD_d^k=c_d$ for every $d\in D$. Under the state updates \eqref{eq:loser-v}--\eqref{eq:spark} with (A2)--(A3), whenever the required selections are defined, the position and velocity identities in \eqref{eq:invariant-state} hold at generation $k+1$ for every role assignment and every realization of the random variables.
\end{proposition}

\begin{proof}
Fix $d\in D$. For a loser, $V_{l,d}^{k}=0$ and $P_{w,d}^k-P_{l,d}^k=c_d-c_d=0$; hence \eqref{eq:loser-v} yields $V_{l,d}^{k+1}=0$, and \eqref{eq:loser-p} gives $P_{l,d}^{k+1}=c_d$. For a runner-up, $V_{u,d}^{k}=0$ and $LD_d^k-P_{u,d}^k=0$ likewise give $V_{u,d}^{k+1}=0$ and $P_{u,d}^{k+1}=c_d$.

For a winner, each spark has $d$th coordinate
\begin{equation}
 Z_{j,d}^k=c_d+|c_d-c_d|N_{j,d}=c_d.
 \label{eq:zero-amplitude}
\end{equation}
Thus every possible selected winner retains $P_{w,d}^{k+1}=c_d$. The winner rules assign its position but do not specify a new winner velocity. Under retention of unassigned components, $V_{w,d}^{k+1}=V_{w,d}^{k}=0$. Condition (A3) preserves the computed interior position and associated velocity components. These cases cover every particle.
\end{proof}

\begin{corollary}\label{cor:invariance}
For each fixed choice of interior coordinates $c$ as in Proposition~\ref{prop:invariant}, the set of population states satisfying \eqref{eq:invariant-state} is invariant under every transition mechanism using \eqref{eq:loser-v}--\eqref{eq:spark} and satisfying (A1)--(A3), whenever the updates are defined. States with different values of a frozen coordinate are therefore unreachable from this set, excluding global neighborhood reachability.
\end{corollary}

\begin{proof}
Condition \eqref{eq:invariant-state} implies $LD_d^k=c_d$ for a leader belonging to the population. Proposition~\ref{prop:invariant} applies inductively.
\end{proof}

The multiplicative factor $|P_w^k-LD^k|$ in \eqref{eq:spark} is decisive: when its $d$th component vanishes, the effective perturbation in coordinate $d$ is a point mass. Randomness in the remaining coordinates cannot restore variation in that direction.

\begin{remark}\label{rem:specification}
The invariant-subspace result holds for the componentwise update \eqref{eq:spark} under (A1)--(A3). Scalar-distance scaling, an externally generated leader, a winner-velocity reset, or independent coordinate reinitialization may destroy a proper frozen-coordinate set. A convergence guarantee must account for the resulting transition mechanism.
\end{remark}

\section{A Counterexample to Universal Convergence}

Consider the two-objective minimization problem on $\Omega=[0,1]^2$ with
\begin{align}
 f_1(x_1,x_2)&=x_1^2+(1-x_2)^2,\label{eq:f1}\\
 f_2(x_1,x_2)&=(1-x_1)^2+(1-x_2)^2.\label{eq:f2}
\end{align}
Both objectives are polynomial and hence smooth in a neighborhood of $\Omega$.

\begin{lemma}\label{lem:pareto}
The Pareto-optimal set of \eqref{eq:f1}--\eqref{eq:f2} on $\Omega$ is
\begin{equation}
 \POS=[0,1]\times\{1\}.
 \label{eq:pos}
\end{equation}
\end{lemma}

\begin{proof}
For any $(x_1,x_2)\in\Omega$ with $x_2<1$, the point $(x_1,1)$ strictly improves both objectives by $(1-x_2)^2$, so $(x_1,x_2)$ is dominated. On $x_2=1$, the objectives reduce to $x_1^2$ and $(1-x_1)^2$. If $0\leq a<b\leq1$, then the first objective is smaller at $a$ and the second is smaller at $b$. Thus no two distinct upper-edge points dominate one another. If a point below the edge dominated an upper-edge point, replacing its second coordinate by $1$ would strictly improve both objectives and give an upper-edge point dominating the latter. This contradicts pairwise nondominance. Therefore exactly the upper edge is Pareto optimal.
\end{proof}

Choose $N$ to be any positive multiple of three (including $N=150$ as in \cite{qiao2026}), let $a_i\in(0,1)$ be distinct, and choose any $c\in(0,1)$. Initialize
\begin{equation}
 P_i^0=(a_i,c)^\top,\qquad V_i^0=(0,0)^\top,
 \quad i=1,\ldots,N.
 \label{eq:init}
\end{equation}
All initial particle positions lie in the \emph{interior} of $\Omega$. No full-support initial law or other assumption in the stated Theorem~1 explicitly excludes this initialization. Under the componentwise update \eqref{eq:spark} and (A1)--(A3), Proposition~\ref{prop:invariant} applied with $D=\{2\}$ gives
\begin{equation}
 P_{i,2}^k=c,\qquad V_{i,2}^k=0
 \quad (i=1,\ldots,N;\ k\geq0)
 \label{eq:frozen}
\end{equation}
for every sample path. For any $x=(x_1,c)$,
\begin{equation}
 \dist_1(x,\POS)
 =(1-c)+\dist(x_1,[0,1])\geq1-c.
 \label{eq:separation}
\end{equation}
The first coordinate, including its possible boundary treatment, does not affect the lower bound.

\begin{proposition}[Failure of Universal Convergence]\label{prop:counterexample}
For \eqref{eq:f1}--\eqref{eq:f2} and \eqref{eq:init}, every transition mechanism using the componentwise update \eqref{eq:spark} and satisfying (A1)--(A3), with defined selections, satisfies along every sample path,
\begin{equation}
 \Delta_1(P^k,\POS)\geq1-c
 \qquad (k\geq0).
 \label{eq:lowerbound}
\end{equation}
In particular,
\begin{equation}
 \Pr\!\left\{\liminf_{k\to\infty}\Delta_1(P^k,\POS)
      \geq1-c\right\}=1.
 \label{eq:liminf}
\end{equation}
For every $0<\varepsilon<1-c$, the event in \eqref{eq:claimed} (including existence of its limit) has probability zero; more strongly, even the event $\{\liminf_{k\to\infty}\Delta_1(P^k,\POS)\leq\varepsilon\}$ has probability zero.
\end{proposition}

\begin{proof}
Equations \eqref{eq:frozen} and \eqref{eq:separation} give \eqref{eq:lowerbound} pathwise, and hence \eqref{eq:liminf}. The pathwise inequality requires neither the existence of an ordinary limit nor any particular noise distribution. For $0<\varepsilon<1-c$, no particle population enters the target neighborhood at any generation, and both convergence events stated in the proposition are empty.
\end{proof}

For $c=1/2$, the separation bound is $1/2$ at every generation. Proposition~\ref{prop:counterexample} disproves universal population-wide convergence for the componentwise interpretation of equation (25) of \cite{qiao2026} under (A1)--(A3).

\begin{corollary}[Coincident-population obstruction]\label{cor:coincident}
For the same biobjective problem, let $a,c\in(0,1)$ and initialize $P_i^0=(a,c)^\top$, $V_i^0=0$ for all $i=1,\ldots,N$, where $N$ is a positive multiple of three. Under (A1)--(A3), for either componentwise or scalar-distance scaling, every particle remains at $(a,c)^\top$ with zero velocity, provided that the required selections are defined and ties are resolved by selection alone. In particular,
\begin{equation}
 \Delta_1(P^k,\POS)=1-c\qquad(k\geq0).
 \label{eq:coincident}
\end{equation}
\end{corollary}
\begin{proof}
All particle differences and all winner--leader differences vanish by (A1). The loser and runner-up updates give zero velocities and unchanged positions. Every spark equals $(a,c)^\top$ under either amplitude convention. Conditions (A2)--(A3) retain the zero velocities and interior positions. Selection among identical positions cannot change them, and induction gives the assertion. Equation \eqref{eq:coincident} follows from \eqref{eq:pos}.
\end{proof}

This construction also applies to $N=150$. For a coincident population, the normalization $f_{m,\max}-f_{m,\min}$ in equation (21) of \cite{qiao2026} vanishes; hence the published performance metric does not by itself define the required selections. Any tie-handling convention that only assigns roles and selects among the generated candidates (and, if needed, resolves archive selections) preserves the coincident population. A rule injecting new state variation would be an additional operation. Theorem~1 states no initialization condition excluding either construction; the distinct-particle result does not rely on population-wide coincidence, but does require componentwise scaling.

\section{Reachability, Monotonicity, and Hitting Probabilities}

\subsection{Support of the update kernels}

The proof of Theorem~1 in \cite{qiao2026} partitions the coordinate intervals into subintervals and asserts a probability $1/n_l$ of falling into each subinterval after the learning operations. This distributional assertion does not follow from \eqref{eq:loser-v}--\eqref{eq:spark}. For fixed learning coefficients, the loser and runner-up updates are affine in the current state (including the leader), with a state-dependent reachable range as the random coefficients vary. For componentwise scaling the winner's Gaussian term in coordinate $d$ has amplitude $|P_{w,d}^k-LD_d^k|$ and becomes deterministic when this scale is zero. With scalar-distance scaling the same degeneration occurs in every coordinate when $P_w^k=LD^k$.

For initialization \eqref{eq:init} under the componentwise update and (A1)--(A3), every generated second coordinate equals $c$. Thus the probability of reaching a coordinate interval disjoint from $\{c\}$ is zero, not $1/n_l$. The global $\varepsilon$-reachability premise therefore fails for the componentwise mechanisms of Proposition~\ref{prop:counterexample}. Corollary~\ref{cor:coincident} gives the same failure under either amplitude interpretation when selection at ties is defined as stated there. The existence of a continuous Gaussian source before state-dependent scaling therefore does not imply that the effective transition kernel has full support.

\subsection{Winner monotonicity}

Equations (24)--(25) of \cite{qiao2026} select the next winner only among newly generated sparks; the parent winner is absent from the candidate set. Consequently the selection mechanism does not imply that the new winner is no worse than its parent.

To see this directly, take $f_1(x)=f_2(x)=x^2$ on $[0,2]$, $P_w^k=1$, and $LD^k=0$. Then $Z_j^k=1+N_j$. The event
\begin{equation}
 \mathcal E=\{0<N_j<1/2\ \text{for all }j=1,\ldots,N_s\}
 \label{eq:bad-event}
\end{equation}
has positive probability when the finitely many sparks are independently sampled from a nondegenerate Gaussian law, a standard sampling choice compatible with the stated rule. On $\mathcal E$, all sparks lie in $(1,3/2)$ and strictly worsen both objective values, yet one of them must be selected. This is a separate failure of the monotonicity argument; an elitist parent--offspring comparison would be an additional update rule.

\subsection{Two-state aggregation and persistence}

The proof in \cite{qiao2026} labels a population as inside or outside the target neighborhood and treats these labels as states of a Markov chain. The distribution of the next label can depend on positions, velocities, leader selection, archive, and other state variables. The Markov property of the binary projection does not follow without a lumpability or equivalent conditional-transition argument.

Moreover, even strictly positive conditional one-step hitting probabilities do not imply almost-sure eventual entry. Let $T_\varepsilon$ be the first generation at which the target population-wide neighborhood is reached, and set
\begin{equation}
 p_k=\Pr\{T_\varepsilon=k\mid T_\varepsilon\geq k\},
 \label{eq:hazard-def}
\end{equation}
whenever $\Pr\{T_\varepsilon\geq k\}>0$. If this conditioning probability is zero for some finite $k$, then $\Pr\{T_\varepsilon=\infty\}=0$ already. In the remaining case, successive conditioning yields
\begin{equation}
 \Pr\{T_\varepsilon=\infty\}=
 \prod_{k=0}^{\infty}(1-p_k).
 \label{eq:hazard-product}
\end{equation}
For the strictly positive sequence $p_k=2^{-(k+1)}$, this product is still positive. No independence assumption is used. Conversely, if $p_k\geq a_k$ for deterministic $a_k\in[0,1)$ with $\sum_{k\geq0}a_k=\infty$, then $\Pr\{T_\varepsilon=\infty\}=0$, because $\prod_k(1-a_k)=0$. This elementary persistence criterion applies without a two-state Markov reduction and is consistent with the general distinction between random-search support and global convergence guarantees \cite{soliswets1981}.

\section{Implications for Convergence Guarantees}

Convergence analysis of population-based algorithms must distinguish
between three properties. \emph{Eventual entry} requires
$T_\varepsilon<\infty$. \emph{Archive retention} ensures that a
satisfactory solution, once stored, remains available in an external
archive. \emph{Population-wide convergence}, as expressed in
\eqref{eq:claimed}, concerns the asymptotic behavior of every current
particle. These properties are not equivalent. An algorithm may
preserve a Pareto-optimal solution in its archive while continuing
to generate particles at a fixed positive distance from the Pareto
set. Theorem~1 of \cite{qiao2026} concerns population-wide
convergence, not merely the preservation of a satisfactory
historical solution.

Full-support exploration, combined with suitable persistence
conditions on conditional hitting probabilities, can establish
eventual entry into a target neighborhood. Such exploration does
not by itself ensure population-wide convergence. Persistent
generation of particles away from the Pareto set may prevent
convergence even when the archive reliably retains optimal
solutions. A population-wide guarantee therefore requires
additional control of subsequent trajectories, for example through
appropriate absorption, survival, or vanishing-exploration
conditions.

A convergence theorem may also be formulated under more
restrictive initialization and transition assumptions. These must
specify leader selection, winner-velocity updates, boundary
operations, and any dynamic-response or archive-feedback
mechanisms that influence the population. The resulting convergence
claim must follow from the transition law of the complete state
process. In particular, for the componentwise update, an archive consisting
solely of particles confined to the invariant coordinate subspace
cannot restore reachability outside that subspace without a mechanism
that introduces variation in the missing coordinate.

\section{Conclusion}

Under the componentwise interpretation of equation (25) of \cite{qiao2026} and assumptions (A1)--(A3), the AMTCSO particle updates preserve invariant coordinate subspaces. For the constructed smooth biobjective problem, every particle remains on $x_2=c<1$, whereas the Pareto-optimal set is $[0,1]\times\{1\}$. The population stays at distance at least $1-c$ at every generation. A coincident zero-velocity population yields a fixed-point obstruction under both componentwise and scalar-distance scaling when the required selections at ties are defined without injecting variation. These pathwise results rule out universal almost-sure convergence for the respective classes of mechanisms.

Theorem~1 of Qiao, Huang, and Meng \cite{qiao2026} contains no stated initialization condition excluding these configurations. Its update specification does not resolve the amplitude interpretation or the selection singularity at coincidence. The uniform-reachability premise fails for the constructed mechanisms, and the winner-monotonicity assertion does not follow from the displayed selection rule. The two-state Markov reduction and almost-sure hitting argument also lack the requisite justification. Eventual entry, archive retention, and convergence of every current population member are mathematically distinct properties and require correspondingly precise hypotheses.

\end{document}